\documentclass[11pt]{article}
\usepackage[margin=1in]{geometry}
\usepackage{amsmath,amssymb,amsthm,mathtools,enumitem,microtype,mathpazo,array}
\usepackage[T1]{fontenc}
\usepackage[style=alphabetic,natbib=true,backend=biber]{biblatex}
\usepackage{tikz}
\usepackage[colorlinks=true,linkcolor=blue,citecolor=blue,urlcolor=blue]{hyperref}
\numberwithin{equation}{section}
\newtheorem{theorem}{Theorem}[section]
\newtheorem{proposition}[theorem]{Proposition}
\newtheorem{lemma}[theorem]{Lemma}
\newtheorem{corollary}[theorem]{Corollary}
\theoremstyle{definition}
\newtheorem{remark}[theorem]{Remark}
\newcommand{\E}{\mathbb E}
\newcommand{\R}{\mathbb R}
\newcommand{\dd}{\,\mathrm d}
\newcommand{\norm}[1]{\left\|#1\right\|}
\newcommand{\KL}{\operatorname{KL}}
\newcommand{\TV}{\operatorname{TV}}
\newcommand{\F}{\mathcal F}

\title{Minimax estimation in entropic optimal transport}
\author{
    Pui Kuen Leung\textsuperscript{1},
    Riku Okada\textsuperscript{2} and
    Samuel Lok-Hei Wong\textsuperscript{2}\\[0.6em]
    \small\textsuperscript{1}Department of Statistics,
    University of Chicago\\
    \small\textsuperscript{2}Committee on Computational and Applied Mathematics, University of Chicago
}
\begin{document}
\maketitle
\begin{abstract}
We study the minimax risk of estimating the entropic optimal
transport cost and the density of its optimal coupling
jointly in the sample size $n$ and the regularization
parameter $\varepsilon$. For the cost $\norm{x-y}^p$ on $[0,1]^d$
with $p>0$, $s=p\wedge2$, and $d>2s$, we establish the
minimax rates
$n^{-s/d}\wedge n^{-1/2}\varepsilon^{1-d/(2s)}$ and 
$1\wedge n^{-1/2}\varepsilon^{-d/(2s)}$ for estimating the cost under absolute loss and the
coupling density under squared Hellinger loss, respectively,
up to logarithmic factors in the lower bounds.
The former holds for $0<\varepsilon\leq1$ and the latter for
$0<\varepsilon\leq c_{d,p}/\log n$ where $c_{d,p} >0$ is a sufficiently small constant. Thus, both problems exhibit a
phase transition at $\varepsilon\asymp n^{-s/d}$. In particular,
uniformly consistent estimation of the coupling density
is possible if and only if $n\varepsilon^{d/s}\to\infty$.
By relating the growth of the Bregman divergence of the entropic optimal transport cost functional to the
geometry of its approximate subdifferential, we reduce the construction of a minimax lower bound to solving a tractable constrained
optimization problem.
\end{abstract}

\section{Introduction}
Entropic optimal transport (EOT) adds a Kullback--Leibler penalty to the classical optimal transport problem, making it strictly convex and efficiently solvable by Sinkhorn's algorithm \cite{cuturi}. For probability distributions $P$ and $Q$ on $[0,1]^d$, a power $p>0$, and a regularization parameter $\varepsilon>0$, the entropic optimal transport cost is defined by
\begin{equation}\label{eq:cost}
 T_\varepsilon(P,Q)=\min_{\pi\in\Pi(P,Q)}\Big\{\int\norm{x-y}^p\dd\pi(x,y)+\varepsilon\KL(\pi\|P\otimes Q)\Big\},
\end{equation}
where $\Pi(P,Q)$ denotes the set of all couplings of $P$ and $Q$. We write $T_0(P,Q)$ for the unregularized transport cost obtained by removing the KL penalty in~\eqref{eq:cost}. In statistical applications, $P$ and $Q$ are unknown and one observes independent samples $X_1,\dots,X_n\sim P$ and $Y_1,\dots,Y_n\sim Q$, with empirical measures $P_n$ and $Q_n$. The minimax risk of estimating $T_\varepsilon(P,Q)$ from these samples is
\[
 R_n(\varepsilon):=\inf_{\widehat T}\sup_{P,Q}\E\big|\widehat T-T_\varepsilon(P,Q)\big|,
\]
where the supremum is over all pairs of distributions on $[0,1]^d$ and the infimum over all estimators based on the two samples.

For the EOT cost, statistical convergence rates are well understood at both ends of the regularization range. 
At $\varepsilon = 0$, the minimax rate for the quadratic cost is $n^{-2/d}$, up to logarithmic factors, when $d>4$ \cite{nwr,mnw}. More generally, for $d\geq 5$, \cite{mnw} establish the rate $n^{-\alpha/d}$, up to logarithmic factors, for a class of $C^\alpha$ costs satisfying suitable growth conditions, where $0<\alpha\leq2$.
On the other hand, when $\varepsilon>0$ is fixed, the empirical estimator $T_\varepsilon(P_n,Q_n)$ achieves the parametric rate $n^{-1/2}$ in every dimension \cite{genevay,mena,dbgln,rs}. Between these two cases, however, the joint dependence on $n$ and $\varepsilon$ remained unknown. For the quadratic cost, the Lipschitz bounds of \cite{stromme} and \cite{gns} give $n^{-1/2}\varepsilon^{-d/2}$, while \cite[Theorems~15 and~18]{groppe} obtain the
uniform bound $n^{-2/d}$ and, up to a logarithmic factor
in $n$, the sharper bound
$n^{-1/2}\varepsilon^{-d(k-1)/(2k)}$, where $k=\lceil d/2\rceil$. Known lower bounds were limited to the unregularized rate when $\varepsilon\log(1/\varepsilon)=o((n\log n)^{-2/d})$ \cite{en,groppe} and the parametric rate $n^{-1/2}$ otherwise. In particular, no minimax lower bound exceeding $n^{-1/2}$ was known once $\varepsilon\gtrsim n^{-2/d}$, and determining the sharp dependence on $\varepsilon$ was highlighted as an open problem by \citet{groppe}.

A related problem is the estimation of the optimal coupling.
The minimum in~\eqref{eq:cost} is attained by a unique
coupling $\pi_\varepsilon^{P,Q}$. We consider estimation of the optimal coupling density $\rho_\varepsilon^{P,Q}
 :=\dd\pi_\varepsilon^{P,Q} / \dd(P\otimes Q)$ and determine the minimax risk
\[
 R_n^\rho(\varepsilon)
 :=\inf_{\widehat\rho}\sup_{P,Q}
 \E H_{P\otimes Q}^2
 \big(\widehat\rho,\rho_\varepsilon^{P,Q}\big),
\]
where $H_\mu^2(f,g)
 :=\int(\sqrt f-\sqrt g)^2\dd\mu$ is the squared Hellinger distance.
Convergence rates for estimating $\rho_\varepsilon^{P,Q}$ are less
understood than those for estimating $T_\varepsilon(P,Q)$. For the quadratic cost and fixed $\varepsilon>0$, 
\cite[Theorem~5]{rs} establish an upper bound of
order $n^{-1}$ on the expected squared $L^2(P\otimes Q)$
error, with exponential dependence on $1/\varepsilon$.
\cite[Theorem~2]{gonzalezmena} obtain the same rate
when one marginal has finite support and the other
is sub-Gaussian. For compactly supported marginals,
\cite[Corollary~3.2]{gonzalezsanz} establish a central
limit theorem for integrals of bounded test functions
against the empirical coupling. For bounded Lipschitz costs on $[0,1]^d$
and $0<\varepsilon\leq1$, the result of \cite[Theorem~8]{stromme}
yields an upper bound of order $n^{-1/4}\varepsilon^{-(d+2)/4}$ on the
expected $L^1(P_n\otimes Q_n)$ error of the empirical coupling
density. However, to our knowledge, no minimax lower bounds for estimating
the density of the optimal entropic coupling were previously known.

\subsection{Main results}
Throughout this subsection, let $p>0$, $s=p\wedge2$,
$d>2s$, $n\geq2$ and $0<\varepsilon\leq1$.
We write $A\lesssim B$ if $A\leq CB$ and
$A\lesssim_{\log} B$ if $A\leq C(\log n)^k B$,
where $C>0$ and $k\geq0$ depend only on $d$ and $p$.
Our first result concerns the joint $(n,\varepsilon)$ minimax rate
for the EOT cost up to a logarithmic factor and establishes
the rate-optimality of the empirical estimator up to this factor.

\begin{theorem}\label{thm:cost}
For $0<\varepsilon\leq1$, we have
\[
    R_n(\varepsilon)\asymp_{\log}
    n^{-s/d}\wedge n^{-1/2}\varepsilon^{1-d/(2s)},
\]
and the empirical estimator $T_\varepsilon(P_n,Q_n)$
achieves the upper bound without a logarithmic loss.
\end{theorem}
Combining Theorem~\ref{thm:cost} with a truncation argument, as in \cite{hw}, extends our rates to sub-Gaussian marginals centered at the same point.

\begin{corollary}\label{cor:subgauss}
Let $\mathcal S$ be the class of pairs of distributions $(P,Q)$ on $\R^d$ satisfying $\int e^{\norm x^2}\dd P(x)\leq2$ and $\int e^{\norm y^2}\dd Q(y)\leq2$. For all $n\geq2$ and $0<\varepsilon\leq1$, the same rate from Theorem~\ref{thm:cost} holds for the minimax risk over $\mathcal{S}$, with the empirical estimator attaining it up to logarithmic factors.
\end{corollary}

\begin{figure}
\centering
\begin{tikzpicture}[x=17cm,y=11cm]
 \fill[black!10] (-0.25,-0.25) -- (-0.083333,-0.25) -- (0,-0.5) -- (-0.25,-0.5) -- cycle;
 \draw[->,black!60] (-0.42,-0.56) -- (0.04,-0.56) node[right,black] {$\varepsilon$ {\footnotesize(log scale)}};
 \draw[->,black!60] (-0.42,-0.56) -- (-0.42,-0.20) node[above,black] {risk {\footnotesize(log scale)}};
 \draw[dashed,black!65] (-0.25,-0.25) -- (-0.25,-0.5) -- (0,-0.5);
 \draw[dashed,black!65] (-0.25,-0.25) -- (-0.083333,-0.25) -- (0,-0.5);
 \draw[line width=1.3pt] (-0.40,-0.25) -- (-0.25,-0.25) -- (0,-0.5);
 \draw[black!40,densely dotted] (-0.25,-0.5) -- (-0.25,-0.56);
 \draw[black!40,densely dotted] (-0.083333,-0.25) -- (-0.083333,-0.56);
 \fill[black!65] (-0.083333,-0.25) circle (1.4pt);
 \fill[black] (-0.25,-0.25) circle (1.6pt);
 \node[below] at (-0.25,-0.56) {\small$n^{-2/d}$};
 \node[below] at (-0.083333,-0.56) {\small$n^{-1/12}$};
 \node[below] at (0,-0.56) {\small$1$};
 \node[left] at (-0.42,-0.25) {\small$n^{-2/d}$};
 \node[left] at (-0.42,-0.5) {\small$n^{-1/2}$};
 \node[above] at (-0.166667,-0.25) {\footnotesize earlier upper bound};
 \node[above] at (-0.145,-0.5) {\footnotesize earlier lower bound};
 \node[above,rotate=-33,inner sep=2pt] at (-0.135,-0.365) {\footnotesize Theorem~\ref{thm:cost}};
\end{tikzpicture}
\caption{The minimax rate of Theorem~\ref{thm:cost} for $p=2$ as a function of $\varepsilon$ (solid line) on logarithmic scales for $d=8$. Dashed lines show the earlier upper bound $n^{-1/4}\wedge n^{-1/2}\varepsilon^{-3}$ \cite[Theorems~15 and~18, with $k=4$]{groppe} and the earlier lower bound. }
\label{fig:rate}
\end{figure}
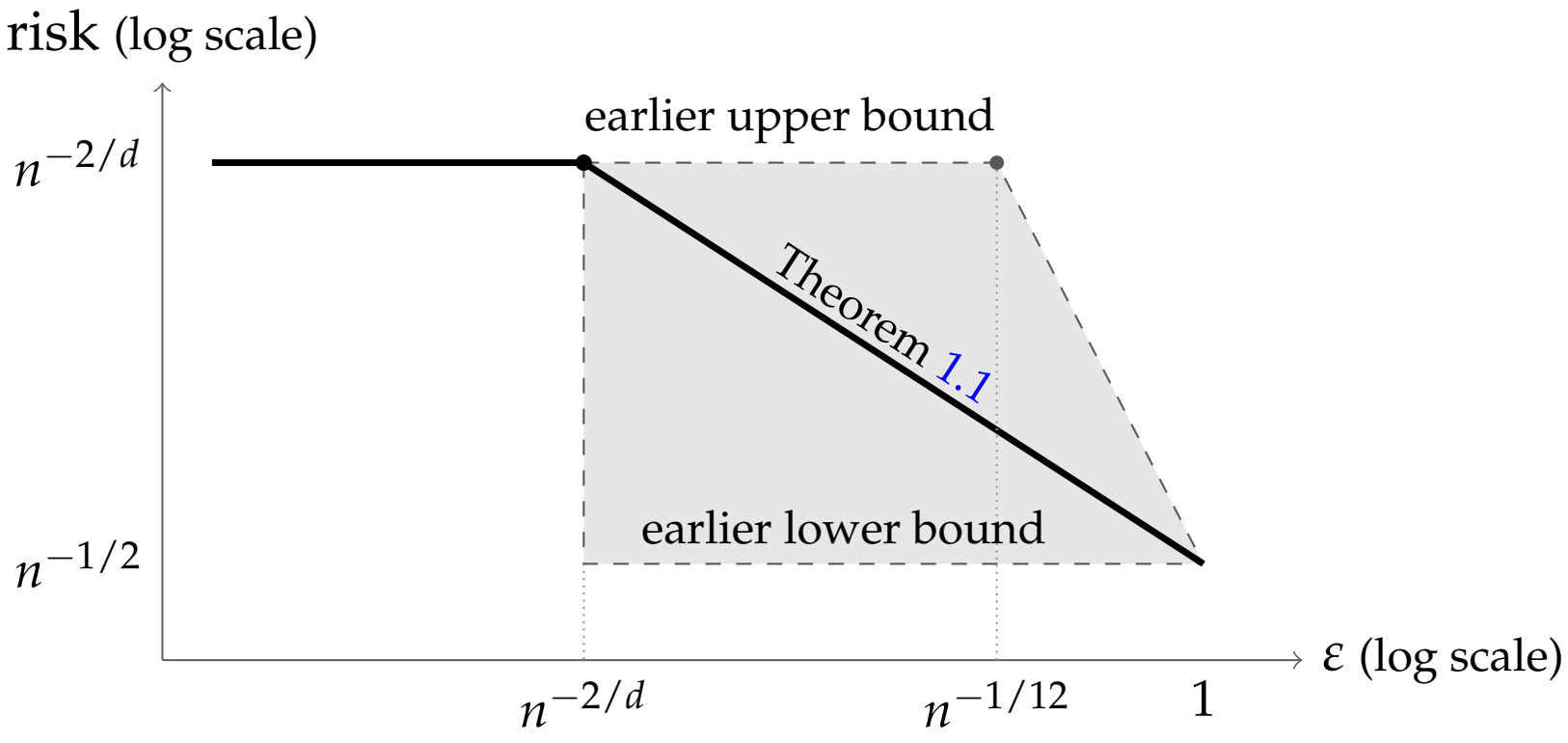

We next consider the minimax risk for estimating the optimal coupling density.
 To estimate the coupling density $\rho_{\varepsilon}^{P,Q}$ at $(x,y)$, we augment
the two samples with $x$ and $y$, respectively, and set
\[
 \widehat\rho_n(x,y)
 :=\rho_\varepsilon^{P_n^x,Q_n^y}(x,y),
 \qquad
 P_n^x=\frac{nP_n+\delta_x}{n+1},
 \quad
 Q_n^y=\frac{nQ_n+\delta_y}{n+1}.
\]

\begin{theorem}\label{thm:coupling}
For $0<\varepsilon\leq c_{d,p}/\log n$, where
$c_{d,p}>0$ is sufficiently small,
\[
    R_n^\rho(\varepsilon)\asymp_{\log}
    1\wedge(n\varepsilon^{d/s})^{-1/2}.
\]
The estimator $\widehat\rho_n$ achieves the upper
bound without a logarithmic loss for all
$0<\varepsilon\leq1$. Moreover, for every sequence $0<\varepsilon_n\leq1$, $R_n^\rho(\varepsilon_n)\to0$ if and only if $n\varepsilon_n^{d/s}\to\infty$.
\end{theorem}

Theorems~\ref{thm:cost} and~\ref{thm:coupling} exhibit
a common phase transition at $\varepsilon\asymp n^{-s/d}$.
Above this threshold, in the regime covered by both
lower bounds, the minimax rate for estimating the
coupling density is larger than that for estimating
the cost by a factor of $1/\varepsilon$, up to logarithmic
factors. At and below this threshold, the cost remains
consistently estimable but at the unregularized rate,
whereas uniformly consistent estimation of the coupling
density is impossible.

\begin{remark}\label{rem:hellinger}
For coupling density estimation, the squared Hellinger loss is particularly natural in the
small-$\varepsilon$ regime. For instance, when $P=Q$ is nonatomic,
the optimal coupling converges weakly to a measure supported
on the diagonal, a set of $(P\otimes P)$-measure zero, which implies that
$\|\rho_\varepsilon^{P,P}\|_{L^2(P\otimes P)}\to\infty$
as $\varepsilon\to0$. The square root of the coupling density,
however, has unit $L^2(P\otimes Q)$ norm for every
$\varepsilon>0$ and every pair of marginals. Squared Hellinger
distance has also been used to quantify the stability
of Schr\"odinger bridges under perturbations of the
marginals \cite[Theorem~2.2]{dlp}.
\end{remark}

\subsection{Notation and duality}\label{sec:setting}
Throughout the paper, we assume $n\geq2$ and write
$\log$ for the natural logarithm. We consider the ground cost $c(x,y)=\norm{x-y}^p$ and $0<\varepsilon\leq1$. We write $P\varphi=\int\varphi\dd P$ and $(\varphi\oplus\psi)(x,y)=\varphi(x)+\psi(y)$; $C_d$, $c_d$, $C_{d,p}$, and $c_{d,p}$ denote positive constants depending only on their indices, which may change from line to line, and $a\lesssim b$ (respectively $a\asymp b$) suppresses positive constants depending only on $d$ and $p$. For probability measures $\mu$ and $\nu$ on the same space, $\TV(\mu,\nu)=\frac12\int|\dd\mu-\dd\nu|$, while $\KL(\mu\|\nu)=\int\log(\dd\mu/\dd\nu)\dd\mu$ and $\chi^2(\mu,\nu)=\int(\dd\mu/\dd\nu-1)^2\dd\nu$ if $\mu\ll\nu$ and $+\infty$ otherwise. For a bounded function $f$, we write
$\operatorname{osc}(f):=\sup f-\inf f$.

For bounded measurable functions $\varphi$ and $\psi$ on $[0,1]^d$ (called potentials), strong duality holds \cite{nutz}:
\begin{equation}\label{eq:dual}
 T_\varepsilon(P,Q)=\max_{\varphi,\psi}\Phi_{P,Q}(\varphi,\psi),\qquad \Phi_{P,Q}(\varphi,\psi):=P\varphi+Q\psi-\varepsilon\int\big(e^{(\varphi\oplus\psi-c)/\varepsilon}-1\big)\dd(P\otimes Q).
\end{equation}
The maximum is attained at optimal potentials $(f,g)$, which are unique $P$-almost everywhere and $Q$-almost everywhere, respectively, up to the shift $(f,g)\mapsto(f+a,g-a)$ for $a\in\R$. The density $\rho=e^{(f\oplus g-c)/\varepsilon}$ of the unique optimal coupling with respect to $P\otimes Q$ satisfies the marginal equations
\begin{equation}\label{eq:marg}
 \int\rho(x,y)\dd Q(y)=1,\qquad\int\rho(x,y)\dd P(x)=1.
\end{equation}
We always extend $f$ and $g$ to all of $[0,1]^d$ by setting, in turn,
\[
 g(y)=-\varepsilon\log\int e^{(f(x)-c(x,y))/\varepsilon}\dd P(x),\qquad f(x)=-\varepsilon\log\int e^{(g(y)-c(x,y))/\varepsilon}\dd Q(y),
\]
which changes $g$ only on a $Q$-null set and $f$ only on a $P$-null set, and ensures that \eqref{eq:marg} holds at every $x,y\in[0,1]^d$.

\section{Minimax lower bounds via subdifferential geometry}\label{sec:bregman}
Let $V$ be a convex functional defined on a convex set $\mathcal{P}$ of probability measures. We show how the geometry of its approximate subdifferential can reduce the construction of minimax lower bounds for estimating its value to a tractable optimization problem.

Fix $P_0\in \mathcal{P}$. Recall that a bounded measurable function $f_0$ is a \emph{subgradient} of $V$ at $P_0$, written $f_0\in\partial V(P_0)$, if 
\[ V(P)-V(P_0)\geq(P-P_0)f_0 \qquad\text{for all }P\in\mathcal{P}. \] 
Fixing $f_0$, perturbing $P_0$ to $P$ then splits the change in value into a linear term and the Bregman divergence $D$ \cite{bregman}:
\begin{equation}\label{eq:bregman}
 V(P)-V(P_0)=(P-P_0)f_0+D(P),\qquad D(P)\geq0.
\end{equation}
Suppose that, for some $M < \infty$, every $P \in \mathcal P$
admits $f_P \in \partial V(P)$ with
$\operatorname{osc}(f_P)\leq M$, so that $ |V(P)-V(P')| \leq M \TV(P,P')$
Taking $f_0$ to be such a subgradient at $P_0$, then $(P_n-P_0)f_0$ estimates the linear term $(P-P_0)f_0$ at rate $O(Mn^{-1/2})$, so any minimax rate slower than $n^{-1/2}$ must come from estimating $D$. 

This leads to a tension between the geometric and
statistical requirements of the construction. On the
one hand, we seek perturbations of $P_0$ that induce
a large Bregman divergence. On the other hand, we
must ensure that the resulting sample mixtures remain
statistically indistinguishable. This trade-off
naturally leads to a constrained optimization problem.

\subsection{A constrained optimization problem and approximate subgradients}
We make use of the method of two fuzzy hypotheses \cite{tsybakov}. Let $\Pi_0$ and $\Pi_1$ be two priors on $\mathcal P$,
and let $\mathbb M_b=\int P^{\otimes n}\dd\Pi_b(P)$
denote the corresponding mixture distributions.
Assuming that $\operatorname{osc}(V)\leq M $, projecting any
estimator onto $[\inf V,\sup V]$ cannot increase its error, so that by Jensen's inequality and total
variation duality, we obtain
\[
\inf_{\widehat T}\sup_P\mathbb E_P|\widehat T-V(P)|
\geq\frac12\left(
\int V\dd\Pi_1-\int V\dd\Pi_0
-M \TV(\mathbb M_0,\mathbb M_1)
\right).
\]
When the priors have the same mean, we have $\int V \dd\Pi_1 - \int V\dd\Pi_0 = \int D\dd\Pi_1 - \int D \dd\Pi_0$. Thus, restricting to these priors, a minimax lower bound is given by the optimal value of:
\begin{equation}\label{eq:priors}
\begin{aligned}
\underset{\Pi_0,\Pi_1}{\operatorname{maximize}}\quad
& \frac12\left(
\int D\dd\Pi_1-\int D\dd\Pi_0
-M \operatorname{TV}(\mathbb M_0,\mathbb M_1)
\right)\\
\text{subject to}\quad
& \int P\dd\Pi_0(P)=\int P\dd\Pi_1(P).
\end{aligned}
\end{equation}
Passing from $V$ to its Bregman divergence $D$ is convenient as it allows us to relate the growth of the functional to the geometry of its subdifferential. Indeed, any $\varphi\in\partial V(P_0)$ satisfies $D(P)\geq(P-P_0)(\varphi-f_0)$, so a sufficiently rich subdifferential $\partial V(P_0)$
can force $D(P_0+tH)$ to grow at least linearly in $t$
along many feasible perturbation directions $H$. 

However, looking at the exact subdifferential can be
too restrictive. For instance, a smooth functional
may have a unique subgradient up to an additive
constant, even when its minimax estimation rate is
slower than $n^{-1/2}$. Instead, we consider the $\eta$-subdifferential \cite{rockafellar}:
\[ \partial_\eta V(P_0) := \{ \varphi\text{ bounded measurable} : V(P) - V(P_0) \geq (P-P_0)\varphi - \eta \text{ for all }P\in\mathcal{P} \},\]
where $\eta \geq 0$. 
In particular, $\partial_0 V(P_0)=\partial V(P_0)$. By~\eqref{eq:bregman}, $\varphi\in\partial_\eta V(P_0)$ if and only if $D(P)\geq(P-P_0)(\varphi-f_0)-\eta$ for all $P$. Consequently, for any set $S\subset\partial_\eta V(P_0)$, 
\begin{equation}\label{eq:support}
 D(P)\geq\sup_{\varphi\in S}(P-P_0)(\varphi-f_0)-\eta\qquad\text{for every }P.
\end{equation}
In convex analysis terms, the right-hand side is the support function of $S-f_0$ evaluated at $P-P_0$.

\subsection{From subdifferential cubes to minimax lower bounds}\label{sec:prop}
To lower-bound the optimal value of~\eqref{eq:priors}, we
seek two priors with the same mean for which the expected
Bregman divergence is substantially larger under $\Pi_1$
than under $\Pi_0$, while the corresponding sample mixtures
remain close in total variation. In the case
where the approximate subdifferential is large enough to contain
a cube, we show that the subdifferential geometry can guide us in this construction. 

\subsubsection{Constructing a family of perturbations}
Suppose that $\partial_\eta V(P_0)$ is large enough to contain
a cube
$
S=\left\{f_0+\sum_{i=1}^m \sigma_i u_i:
\sigma\in[-1,1]^m\right\}.
$
 Then \eqref{eq:support} gives
\[
 D(P)\geq\sum_{i=1}^m\big|(P-P_0)u_i\big|-\eta\qquad\text{for every }P,
\]
Since this lower bound depends on $P$ only through the
coordinates $(P-P_0)u_i$, we seek to construct a family
of distributions parametrized by these coordinates.
For a scale $\gamma>0$ to be chosen later
and each $z\in[-1,1]^m$, we seek a distribution
$P\in\mathcal P$ satisfying
\begin{equation}\label{eq:coordinate_constraints}
(P-P_0)u_i=\gamma z_i,\qquad i=1,\ldots,m.
\end{equation}
For fixed $\gamma$ and $z$, all distributions
satisfying~\eqref{eq:coordinate_constraints} yield
the same lower bound on $D(P)$. Among these, we
would like to choose a distribution that is
statistically difficult to distinguish from $P_0$.
This motivates minimizing $\chi^2(P,P_0)$ subject
to~\eqref{eq:coordinate_constraints}.

To this end, write $h=\dd P/\dd P_0-1$ and set
$v_i=u_i-P_0u_i$. Since $P_0h=0$, we have
\[
(P-P_0)u_i=\langle h,v_i\rangle_{L^2(P_0)}.
\]
Thus, the constraints in~\eqref{eq:coordinate_constraints}
uniquely determine the orthogonal projection of $h$ onto
$\operatorname{span}\{v_1,\ldots,v_m\}$. Since $\chi^2(P,P_0)=\|h\|_{L^2(P_0)}^2$, we therefore
seek a perturbation of the form $h=\sum_{j=1}^m a_jv_j$. Let $\Sigma$ be the covariance matrix of $(u_1,\ldots,u_m)$
under $P_0$, which we assume is invertible. The 
constraints then reduce to $\Sigma a=\gamma z$. Solving
for $a$ yields the affine family
\[
P_z=P_0+\sum_{i=1}^m z_i k_i,
\qquad
\dd k_i=\gamma\sum_{j=1}^m(\Sigma^{-1})_{ij}v_j\dd P_0.
\]
Provided $P_z\in\mathcal P$ for every $z\in[-1,1]^m$, each
$P_z$ minimizes $\chi^2(P,P_0)$ subject to the corresponding
coordinate constraints. By construction, $(P_z-P_0)u_i=\gamma z_i$, so that
\begin{equation}\label{eq:bregman_lower_bound}
D(P_z)\geq\gamma\|z\|_1-\eta,
\qquad z\in[-1,1]^m.
\end{equation}

\subsubsection{Constructing the priors}
We now restrict attention to priors supported on
the affine family $\{P_z:z\in[-1,1]^m\}$.
Let $\Pi_b$ be the law of $P_Z$ when $Z\sim\mu_b$,
where $\mu_b$ is a probability measure on $[-1,1]^m$
for $b=0,1$. Since $P_z$ is affine in $z$, the
common-mean constraint in~\eqref{eq:priors} is
satisfied whenever
\[
 \int z\dd\mu_0(z)=\int z\dd\mu_1(z).
\]
We next consider how to choose $\mu_0$ and $\mu_1$ to
obtain a large separation in expected Bregman divergences
subject to this constraint. Integrating ~\eqref{eq:bregman_lower_bound} provides the lower bound $\int D\dd\Pi_1\geq \gamma\int\|z\|_1\dd\mu_1(z)-\eta$. To lower-bound the difference
$\int D\dd\Pi_1-\int D\dd\Pi_0$, we also seek a
corresponding upper bound on $\int D\dd\Pi_0$.
Suppose, therefore, that for some $C\geq 1$,
\begin{equation}\label{eq:l1-cone}
    \gamma\|z\|_1-\eta
    \leq D(P_z)
    \leq C\gamma\|z\|_1+\eta
\end{equation}
The separability of the $\ell_1$ norm suggests
considering product measures
$\mu_b=\Lambda_b^{\otimes m}$, where $\Lambda_b$
is a probability measure on $[-1,1]$. Indeed, the
common-mean constraint is then satisfied by matching
the first moments of $\Lambda_0$ and $\Lambda_1$,
while
\[
 \int D\dd\Pi_1-\int D\dd\Pi_0
 \geq\gamma m\left(
 \int|x|\dd\Lambda_1-C\int|x|\dd\Lambda_0
 \right)-2\eta.
\]

\subsubsection{Controlling the total variation penalty by matching moments}
We now consider how to choose $\Lambda_0$ and $\Lambda_1$ so as to
control the total variation penalty in~\eqref{eq:priors}. Since $P_z$ is affine in $z$, multilinearity of the tensor
product gives
$
P_z^{\otimes n}
=\sum_{|\alpha|\leq n}z^\alpha\nu_\alpha,
$
where $\alpha$ is a multi-index and the
$\nu_\alpha$ are finite signed measures independent of $z$.
Consequently,
\[
\mathbb M_1-\mathbb M_0
=\sum_{|\alpha|\leq n}\nu_\alpha
\int z^\alpha\dd(\mu_1-\mu_0)(z).
\]
This suggests also matching higher-order moments of
$\Lambda_0$ and $\Lambda_1$ to cancel the low-degree terms
in the difference between the sample mixtures. Indeed, suppose $\Lambda_0$ and $\Lambda_1$ match their
first $K$ moments. For any multi-index $\alpha$ with
$|\alpha|\leq K$, independence gives
\[
\int z^\alpha\dd\mu_0(z)
=\prod_{i=1}^m\int x^{\alpha_i}\dd\Lambda_0(x)
=\prod_{i=1}^m\int x^{\alpha_i}\dd\Lambda_1(x)
=\int z^\alpha\dd\mu_1(z).
\]
Thus, all terms of total degree at most $K$ cancel.
As we show below, the remaining terms can be controlled
in terms of the $\chi^2$-divergences associated with
varying one coordinate at a time.

On the other hand, since $x\mapsto|x|$ is not a polynomial,
matching finitely many moments need not force the first
absolute moments to coincide. This leads to a one-dimensional
moment-matching problem \cite{lns,cailow}, in which we seek
probability measures $\Lambda_0$ and $\Lambda_1$ on $[-1,1]$
that match their first $K$ moments while making
\[
\int|x|\dd\Lambda_1(x)-C\int|x|\dd\Lambda_0(x)
\]
as large as possible. 

\subsubsection{A general lower bound}
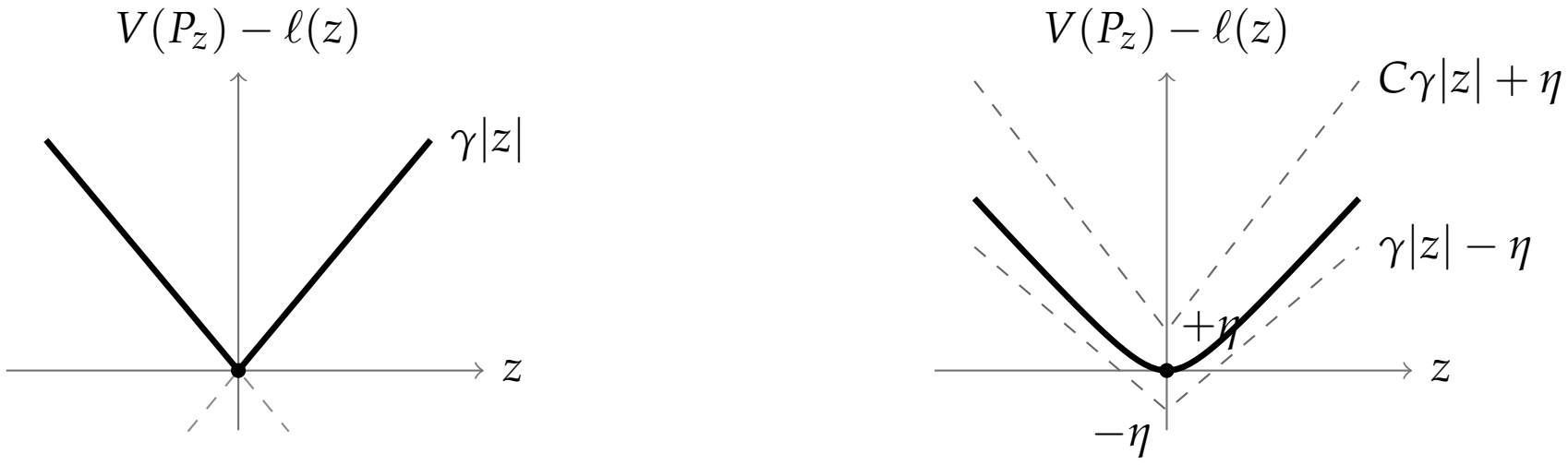
\begin{figure}[ht]
\centering
\begin{tikzpicture}[scale=0.95]
 \draw[->,black!55] (-1.75,0) -- (1.85,0) node[right,black] {\footnotesize$z$};
 \draw[->,black!55] (0,-0.45) -- (0,2.25) node[above,black] {\footnotesize$V(P_z)-\ell(z)$};
 \draw[dashed,black!45] (-0.38,-0.46) -- (0,0) -- (0.38,-0.46);
 \draw[line width=1.25pt] (-1.45,1.74) -- (0,0) -- (1.45,1.74);
 \fill (0,0) circle (1.6pt);
 \node[right] at (1.45,1.74) {\footnotesize$\gamma|z|$};
 \node at (0,-0.9) {\small(a) Exact subgradient ($\eta=0$)};

 \begin{scope}[xshift=7.0cm]
  \draw[->,black!55] (-1.75,0) -- (1.85,0) node[right,black] {\footnotesize$z$};
  \draw[->,black!55] (0,-0.45) -- (0,2.25) node[above,black] {\footnotesize$V(P_z)-\ell(z)$};
  \draw[dashed,black!60] (-1.45,2.185) -- (0,0.30) -- (1.45,2.185);
  \draw[dashed,black!60] (-1.45,0.9325) -- (0,-0.30) -- (1.45,0.9325);
  \draw[line width=1.25pt,domain=-1.45:1.45,samples=60] plot (\x,{1.1*(sqrt(\x*\x+0.09)-0.3)});
  \fill (0,0) circle (1.6pt);
  \node[right] at (1.45,2.185) {\footnotesize$C\gamma|z|+\eta$};
  \node[right] at (1.45,0.93) {\footnotesize$\gamma|z|-\eta$};
  \node[right,inner sep=1.5pt] at (0.04,0.30) {\footnotesize$+\eta$};
  \node[below left,inner sep=1.5pt] at (-0.04,-0.30) {\footnotesize$-\eta$};
  \node at (0,-0.9) {\small(b) Approximate subgradient ($\eta>0$)};
 \end{scope}
\end{tikzpicture}
\caption{
(a)~When $\eta=0$, multiple exact subgradients in $\partial V(P_0)$
support $V(P_z)-\ell(z)$ from below (dashed lines), yielding an exact
cone. (b)~For $\eta>0$, $V(P_z)-\ell(z)$ may be smooth, yet
$\eta$-subgradients still bound it below by $\gamma|z|-\eta$ while a
matching upper bound holds up to $C\gamma|z|+\eta$.}
\label{fig:cone}
\end{figure}

The following proposition formalizes the preceding
construction. We relax the requirement that
$\partial_\eta V(P_0)$ contain a cube by working
directly with the two-sided approximate $\ell_1$-cone
condition~\eqref{eq:l1-comparison} (Figure~\ref{fig:cone}).
Since the priors have matching first moments, we
may subtract any affine function of $z$ without
affecting the difference in expectations.

\begin{proposition}\label{prop:fuzzy}
Let $P_z=P_0+\sum_{i=1}^m z_i k_i$, $z\in[-1,1]^m$,
be an affine family contained in $\mathcal P$, where
$k_1,\ldots,k_m$ are finite signed measures of total mass zero.
Suppose that, for some affine function $\ell:\mathbb R^m\to\mathbb R$
and constants $\gamma>0$, $C\geq1$ and $\eta\geq0$,
\begin{equation}\label{eq:l1-comparison}
    \gamma\|z\|_1-\eta
    \leq V(P_z)-\ell(z)
    \leq C\gamma\|z\|_1+\eta
\end{equation}
for every $z\in[-1,1]^m$. Define
\[
    \chi^2:=
    \sup_{\substack{1\leq i\leq m\\
                    z\in[-1,1]^m:z_i=0}}
    \int\left(\frac{\dd k_i}{\dd P_z}\right)^2\dd P_z.
\]
Assume that $z\mapsto V(P_z)$ is Borel measurable and let
$M $ be an upper bound on its oscillation.
If $K\geq5\log(n\vee m)$ is an integer and
$n\chi^2\leq e^{-3}K$, then the optimal value $\mathrm{OPT}$ of~\eqref{eq:priors} satisfies
\[
\mathrm{OPT} \geq \frac{\gamma m}{80CK} - \eta - n^{-4}M ,
\]
\end{proposition}
\begin{proof}
Let $\Lambda_0,\Lambda_1$ be probability measures on $[-1,1]$
sharing their first $K$ moments, and let
$\mu_b=\Lambda_b^{\otimes m}$ ($b=0,1$).
Let $\Pi_b$ be the law of $P_z$ under $z\sim\mu_b$.
Because $\Lambda_0$ and $\Lambda_1$ share their first moment
and $z\mapsto P_z$ is affine, the priors satisfy the
common-mean constraint in~\eqref{eq:priors}. Moreover, the
affine function $\ell$ has the same expectation under
$\mu_0$ and $\mu_1$, while
\[
    \int\|z\|_1\dd\mu_b(z)=m\int|x|\dd\Lambda_b(x).
\]
Integrating the lower bound of~\eqref{eq:l1-comparison}
against $\mu_1$ and the upper bound against $\mu_0$
therefore gives
\[    \delta
    :=\int V\dd\Pi_1-\int V\dd\Pi_0
    =\int D\dd\Pi_1-\int D\dd\Pi_0
    \geq\gamma m\left(
        \int|x|\dd\Lambda_1-C\int|x|\dd\Lambda_0
    \right)-2\eta.
\]
By Lemma~\ref{lem:abs}, for any $0<a\leq1/(4K)$ we may
choose $\Lambda_0,\Lambda_1$ matching their first $K$
moments with
\[
    \int|x|\dd\Lambda_1\geq\frac{a}{1+3Ka},
    \qquad
    \int|x|\dd\Lambda_0\leq6Ka^2.
\]
Choosing $a=1/(20CK)$ gives $3Ka\leq3/20$ and
$6CKa^2=3a/10$, from which we have
\[
    \delta
    \geq\gamma m\left(\frac{a}{1+3Ka}-6CKa^2\right)-2\eta
    \geq\frac{\gamma m}{40CK}-2\eta.
\]

Now let
\[
    \mathbb M_b=\int P^{\otimes n}\dd\Pi_b(P)
    =\int P_z^{\otimes n}\dd\mu_b(z)
\]
be the $n$-sample mixture under $\Pi_b$.
By Lemma~\ref{lem:tv}, since $n\chi^2\leq e^{-3}K$
and $K\geq5\log(n\vee m)$, we have
\[
    \TV(\mathbb M_0,\mathbb M_1)
    \leq me^{-K}
    \leq m(n\vee m)^{-5}
    \leq n^{-4}.
\]
Since $(\Pi_0,\Pi_1)$ is feasible for~\eqref{eq:priors},
its optimal value is bounded below by
\[
    \frac12\left(
        \delta-M \TV(\mathbb M_0,\mathbb M_1)
    \right)
    \geq\frac{\gamma m}{80CK}-\eta-n^{-4}M ,
\]
which proves the claim.
\end{proof}

Thus, for $m\leq n$, taking $K\asymp\log n$ and neglecting
the residual term $n^{-4}M $ whenever it is of smaller
order, constructing a minimax lower bound amounts to the optimization problem:
\begin{equation}\label{eq:reduced-program}
\begin{array}{ll}
 \text{maximize}
 & \displaystyle\frac{\gamma m}{\log n}\\[6pt]
 \text{subject to}
 & \gamma\|z\|_1-\eta
   \leq V(P_z)-\ell(z)
   \leq C\gamma\|z\|_1+\eta,\\[4pt]
 & P_z\in\mathcal P,\quad
   n\chi^2\leq c\log n,\quad
   \eta\leq c'\dfrac{\gamma m}{\log n},
\end{array}
\end{equation}
where the maximization is over affine perturbation families
$\{P_z:z\in[-1,1]^m\}$, affine functions $\ell$, and scales
$\gamma>0$, with $C$ uniformly bounded and $c,c'>0$
sufficiently small.

\section{Lower bounds}\label{sec:lower}

\subsection{Warm-up: unregularized optimal transport}\label{sec:warmup}
To illustrate \eqref{eq:reduced-program} in a simpler setting, we consider the problem of estimating the unregularized optimal transport cost. We start with the squared 2-Wasserstein distance
\[
   T_0(P,Q)= W_2^2(P,Q)
    :=\inf_{\pi\in\Pi(P,Q)}
    \int \|x-y\|^2\dd\pi(x,y).
\]
For the purpose of establishing a minimax lower bound, it suffices
to fix the second marginal at some $Q_0$ and consider the
convex functional $V(P):=W_2^2(P,Q_0)$.

We first seek a distribution $P_0$ at which the subdifferential of $V$
contains a cube. A simple choice is $P_0 = Q_0$, where $V(P_0)=0$
and $0\in\partial V(P_0)$. Moreover, any function $b$
satisfying $b(x)-b(y)\leq\|x-y\|^2$ for all $x,y$ in the support of $P_0$ is a subgradient
at $P_0$ when $V$ is restricted to distributions on
that support, since integrating this inequality
against any coupling of $P$ and $P_0$ gives $V(P)\geq(P-P_0)b.$ To construct a cube of such subgradients, take $P_0 = Q_0$
to be uniform on $m$ pairs of points $v_i^\pm$ in
$[0,1]^d$, with distance $h$ within each pair and
distance at least $h$ between any two distinct points, noting that such a configuration exists whenever $mh^d \lesssim 1$.
For each $\sigma\in[-1,1]^m$, define $b_\sigma(v_i^\pm):=\pm\frac{h^2}{2}\sigma_i$. Then we have $b_\sigma(x)-b_\sigma(y)
    \leq h^2\leq\|x-y\|^2$. Thus, we have
    \[
    \left\{\sum_{i=1}^m\sigma_i u_i:
    \sigma\in[-1,1]^m\right\}
    \subseteq\partial V(P_0),\qquad   u_i:=\frac{h^2}{2}
    (\mathbf{1}_{\{v_i^+\}}-\mathbf{1}_{\{v_i^-\}}).
\]
Since the $u_i$ are centered under $P_0$ and have
disjoint supports, their covariance matrix is diagonal,
with $\operatorname{Var}_{P_0}(u_i)=h^4/(4m)$.
The minimum-$\chi^2$ perturbation construction of the previous section therefore gives
\[
    P_z=P_0+\frac{t}{2m}\sum_{i=1}^m
    z_i(\delta_{v_i^+}-\delta_{v_i^-}),
    \qquad z\in[-1,1]^m,
\]
where we have parametrized $\gamma=th^2/(2m)$.
To compute $D(P_z)$, consider the coupling
$\pi_z^*\in\Pi(P_z,P_0)$ supported on the $m$ pairs,
whose restriction to each pair, in the order
$(v_i^+,v_i^-)$, is given by
\begin{equation}\label{eq:explicit-coupling}
 \frac{1}{2m}
 \begin{pmatrix}
  1-t(-z_i)_+ & t(z_i)_+ \\
  t(-z_i)_+ & 1-t(z_i)_+
 \end{pmatrix}.
\end{equation}
This coupling transports
mass $t|z_i|/(2m)$ across each pair and leaves the
remaining mass in place. Taking $\sigma_i=\operatorname{sgn}(z_i)$
in the subgradient inequality gives
\[
 \frac{th^2}{2m}\|z\|_1
 \leq D(P_z)=W_2^2(P_z,P_0)
 \leq \int\|x-y\|^2\dd\pi_z^*
 =\frac{th^2}{2m}\|z\|_1.
\]
Thus, applying
\eqref{eq:reduced-program} with $\chi^2=t^2 / m$, the construction of a
minimax lower bound reduces to
\begin{equation}\label{eq:quadratic-opt}
        \operatorname*{maximize}_{m,h,t}\;
    \frac{th^2}{\log n}
    \quad\text{subject to}\quad
    \begin{cases}
        mh^d\lesssim1,\\
        0<t\leq1,\\
        nt^2/m\lesssim\log n.
    \end{cases}
\end{equation}
For $d>4$, the program is solved, up to constant factors, by $m\asymp n/\log n$, $h\asymp m^{-1/d}$, $t\asymp1$, recovering the known minimax lower bound of order
$n^{-2/d}$ up to logarithmic factors \cite{nwr,mnw}.

\subsubsection{General $p > 0$}
For the ground cost $c(x,y)=\|x-y\|^p$ with $p > 0$, the same computation as above shows that the choice $Q_0=P_0$ yields an exact $\ell_1$ cone for the unregularized cost:
\[
T_0(P_z,P_0)=\frac{1}{2m} th^p\|z\|_1.
\]
For $p>2$, the scale $h^p$ is smaller than the quadratic scale $h^2$. This reflects the degeneracy of the Hessian of $H(w)=\|w\|^p$ at the origin. Away from the origin, however, the Hessian of $H$ is positive definite, suggesting that separating the reference marginals may yield a larger nonlinear variation of the transport cost. Making this modification does not increase the information cost, since for the same perturbation family, $\chi^2=t^2/m$ holds independently of the locations of the support points $v_i^\pm$ and of the choice of the fixed second marginal $Q_0$. 

More precisely, we can take $Q_0$ to be a translate of $P_0$: first place the support points $v_i^\pm$ in a sufficiently small cube and set $Q_0=(\operatorname{Id}+v)_\# P_0$ for a fixed displacement $v\neq0$, chosen so that both supports lie in $[0,1]^d$. For the sake of concreteness, we choose $v = \frac{1}{2}e_1$ where $e_1$ is the first coordinate basis vector. Then identifying the support of $Q_0$ with that of $P_0$ by translation, we have
\begin{equation}\label{eq:translate}
c(u,u'+v) =H(v+u'-u)=H(v)+\langle\nabla H(v),u'-u\rangle +D_H(v+u'-u,v),
\end{equation}
where $D_H$ denotes the Bregman divergence associated with $H$. Since every coupling $\pi\in\Pi(P_z,P_0)$ satisfies
\[
\int (H(v)+\langle\nabla H(v),u'-u\rangle)\dd\pi(u,u')
=H(v)-\langle\nabla H(v),(P_z-P_0)\operatorname{Id}\rangle,
\]
the constant and linear terms contribute an affine function $\ell_0(z)$ independent of the coupling.
Consequently, we have 
\[ T_0(P_z,Q_0)
=\widetilde T_0(P_z,P_0)+\ell_0(z),\]
where $\ell_0$ is affine and $\widetilde T$ is the transport cost associated with the effective ground cost $\widetilde c(u,u')=D_H(v+u'-u,v)$.  

\begin{lemma}\label{lem:effective-cost}
Let $p>0$ and $s=p\wedge2$. Suppose that the
support points $v_i^\pm$ lie in $[0,1/(4\sqrt d)]^d$
and let $Q_0=(\operatorname{Id}+v)_\#P_0$, where
$v=0$ for $p\leq2$ and $v=e_1/2$ for $p>2$.
Then there exists $\widetilde c$
satisfying
\[
 a_p\|u-u'\|^s
 \leq\widetilde c(u,u')
 \leq b_p\|u-u'\|^s
\]
for all $u,u'\in\operatorname{supp}P_0$ and some
constants $0<a_p\leq b_p$, such that
\[
 T_\varepsilon(P_z,Q_0)
 =\widetilde T_\varepsilon(P_z,P_0)+\ell_0(z)
\]
for every $\varepsilon\geq0$ and $z\in[-1,1]^m$,
where $\ell_0$ is affine and $\widetilde T_\varepsilon$
denotes the transport cost associated with
$\widetilde c$. Moreover, the optimal couplings
correspond under translation of the second coordinate
by $v$.
\end{lemma}
\begin{proof}
For $p\leq2$, the claim holds with $\widetilde c=c$,
$a_p=b_p=1$ and $\ell_0=0$.
Suppose $p>2$ and write $H(w)=\|w\|^p$. Identifying
the support of $Q_0$ with that of $P_0$ by translation,
we have
\[
 c(u,u'+v)
 =H(v)+\langle\nabla H(v),u'-u\rangle
 +\widetilde c(u,u'),
\]
where $\widetilde c(u,u')=D_H(v+u'-u,v)$.
Since $\|u-u'\|\leq1/4$, \eqref{eq:translate} gives
\[
 \frac14\leq\|v+t(u'-u)\|\leq\frac34,
 \qquad t\in[0,1].
\]
On this annulus, the Hessian
\[
 \nabla^2 H(w)
 =p\|w\|^{p-2}I_d
 +p(p-2)\|w\|^{p-4}ww^\top
\]
is bounded above and below by positive multiples
of the identity depending only on $p$. Taylor's
theorem therefore gives
\[
 a_p\|u-u'\|^2
 \leq\widetilde c(u,u')
 \leq b_p\|u-u'\|^2
\]
for some constants $0<a_p\leq b_p$.
For every $\pi\in\Pi(P_z,P_0)$, the constant and
linear terms contribute
\[
 \ell_0(z)
 \coloneqq H(v)
 -\langle\nabla H(v),(P_z-P_0)\operatorname{Id}\rangle,
\]
which is independent of $\pi$ and affine in $z$.
Moreover, translating the second coordinate by $v$
defines a bijection between $\Pi(P_z,P_0)$ and
$\Pi(P_z,Q_0)$ and does not change the KL divergence
relative to the respective product measures.
\end{proof}

Henceforth, we adopt the construction of
Lemma~\ref{lem:effective-cost} and identify the
support of $Q_0$ with that of $P_0$ by translation. We continue to write
$\pi_z^*\in\Pi(P_z,Q_0)$ for the coupling
in~\eqref{eq:explicit-coupling} with its second
coordinate translated by $v$. The same subgradient argument as in the
quadratic case and evaluation at $\pi_z^*$ give
\begin{equation}\label{eq:pcone}
    a_p\frac{th^s}{2m}\|z\|_1
    \leq T_0(P_z,Q_0)-\ell_0(z)
    \leq b_p\frac{th^s}{2m}\|z\|_1.
\end{equation}
Proposition \ref{prop:fuzzy} then reduces the unregularized lower bound to the same optimization problem as \eqref{eq:quadratic-opt}, with $h^2$ replaced by $h^s$, yielding the minimax lower bound
\[
\inf_{\widehat T}
\sup_{\mu,\nu\in\mathcal{P}([0,1]^d)}
\mathbb{E}_{\mu,\nu}
\big|\widehat T-T_0(\mu,\nu)\big|
\gtrsim
n^{-s/d}(\log n)^{s/d-1}
\]
for $d > 2s$. 

\subsection{The entropic cost}\label{sec:entropic}
We now consider the entropically regularized cost. Let $V(P):=T_\varepsilon(P,Q_0)$ where $Q_0$ is the same construction as that of the unregularized case. The reduction to the effective ground cost in the previous section remains valid for $\varepsilon>0$, so there is an affine function $\ell_0$ such that $T_\varepsilon(P_z,Q_0)
=\widetilde T_\varepsilon(P_z,P_0)+\ell_0(z)$.
For $\varepsilon>0$, the optimal potentials are unique
on the support of $P_0$ up to an additive constant.
Thus, the exact subdifferential cube of the unregularized
problem is no longer available. Following
Section~\ref{sec:prop}, we instead seek a cube in the
approximate subdifferential. To this end, we halve the 
unregularized potentials
to obtain an approximation error exponentially small
in $h^s/\varepsilon$.

\begin{lemma}\label{lem:comparison}
Let $p>0$ and $s=p\wedge2$. For every
$\varepsilon>0$ and $0<t\leq1$, 
\begin{equation}\label{eq:two-sided}
 \frac{a_pth^s}{4m}\|z\|_1-\eta
 \leq T_\varepsilon(P_z,Q_0)-\ell(z)
 \leq \frac{b_pth^s}{2m}\|z\|_1,
\end{equation}
for every $z\in[-1,1]^m$, where
$\ell(z)=\ell_0(z)+\varepsilon\log(2m)$.
\end{lemma}

\begin{proof}
For the upper bound, evaluating the entropic objective at
an optimal unregularized coupling and noting that its mutual
information is at most the entropy $\log(2m)$ of $Q_0$, we
obtain from \eqref{eq:pcone}
\[
 T_\varepsilon(P_z,Q_0)
 \leq T_0(P_z,Q_0)+\varepsilon\log(2m)
 \leq \ell(z)+ \frac{b_p th^s}{2m}\|z\|_1.
\]

For the lower bound, for each
$\sigma\in[-1,1]^m$, define $b_\sigma(v_i^\pm):=\pm a_ph^s\sigma_i/4$, which are the unregularized potentials scaled down by a factor of 2. For any two distinct support points $u,u'$, we have
$b_\sigma(u)-b_\sigma(u')\leq a_ph^s/2$ and
$\widetilde c(u,u')\geq a_ph^s$. Hence
\begin{equation}\label{eq:margin}
 b_\sigma(u)-b_\sigma(u')-\widetilde c(u,u')
 \leq-\frac{a_ph^s}{2},\qquad u\neq u'.
\end{equation}
Define the entropic transform of $-b_\sigma$ by
\[
 \varphi_\sigma(u)
 =-\varepsilon\log\int
 e^{(-b_\sigma(u')-\widetilde c(u,u'))/\varepsilon}
 \dd P_0(u').
\]
Separating the diagonal term and using \eqref{eq:margin},
we obtain
\[
 \begin{aligned}
 \varphi_\sigma(u)
 &=\varepsilon\log(2m)+b_\sigma(u)-\varepsilon\log\left(
 1+\sum_{u'\neq u}
 e^{(b_\sigma(u)-b_\sigma(u')
       -\widetilde c(u,u'))/\varepsilon}
 \right)\\
 &\geq\varepsilon\log(2m)+b_\sigma(u)-\eta,
 \end{aligned}
\]
where $\eta=\varepsilon(2m-1)e^{-a_ph^s/(2\varepsilon)}$.
By construction,
\[
 \int e^{(\varphi_\sigma(u)-b_\sigma(u')
              -\widetilde c(u,u'))/\varepsilon}\dd P_0(u')=1,
\]
so entropic duality gives, for every probability
measure $P$ supported on $\operatorname{supp}P_0$,
\[
 \begin{aligned}
 \widetilde T_\varepsilon(P,P_0)
 &\geq P\varphi_\sigma-P_0b_\sigma\\
 &\geq\varepsilon\log(2m)+(P-P_0)b_\sigma-\eta.
 \end{aligned}
\]
Since $\widetilde T_\varepsilon(P_0,P_0)
\leq\varepsilon\log(2m)$, we have therefore recovered
an approximate subdifferential cube:
\[
 \{b_\sigma:\sigma\in[-1,1]^m\}
 \subseteq\partial_\eta\widetilde V(P_0),
\]
where $\widetilde V(P):=\widetilde T_\varepsilon(P,P_0)$
is restricted to probability measures on
$\operatorname{supp}P_0$.
Taking $P=P_z$ in the preceding dual bound and
maximizing over $\sigma$ gives
\[
 \widetilde T_\varepsilon(P_z,P_0)
 \geq\varepsilon\log(2m)
 +\frac{a_pth^s}{4m}\|z\|_1-\eta.
\]
Adding $\ell_0(z)$ completes the proof. 
\end{proof}

Applying Proposition~\ref{prop:fuzzy}, the lower-bound program is
\begin{equation}\label{eq:entropic-opt}
    \operatorname*{maximize}_{m,h,t}\;
    \frac{th^s}{\log n}
    \quad\text{subject to}\quad
    \begin{cases}
        mh^d\lesssim1,\\
        0<t\leq1,\\
        nt^2/m\lesssim\log n,\\
        \eta\lesssim th^s / \log n,
    \end{cases}
\end{equation}
where $\eta=\varepsilon(2m-1)e^{-2A_ph^s/\varepsilon}$. This is the same program as that of the unregularized case, but with one extra constraint. 
For $d>2s$, sufficiently large $n$, and
$\varepsilon\leq c_{d,p}/\log n$ with $c_{d,p}$ sufficiently small,
we can take $m\asymp\frac{n}{\log n} \wedge(\varepsilon\log n)^{-d/s}$,
$h\asymp m^{-1/d}$, $t\asymp\sqrt{\frac{m\log n}{n}}$, giving 
\[
    R_n(\varepsilon)\gtrsim
    n^{-s/d}(\log n)^{s/d-1}
    \wedge
    n^{-1/2}\varepsilon^{1-d/(2s)}(\log n)^{-(d-s)/(2s)}.
\]
For larger $\varepsilon$ or bounded $n$, the desired lower
bound follows from the parametric lower bound. This completes the proof of the lower bound in
Theorem~\ref{thm:cost}.

\subsection{The optimal coupling density}
\label{sec:coupling-lower}
For estimating the optimal coupling density in squared Hellinger
loss, we again reduce the construction of a minimax lower bound
to a constrained optimization problem. We first apply Assouad's lemma to obtain a lower bound for estimating the auxiliary coupling
density $\rho_z^*=\dd\pi_z^*/\dd(P_z\otimes Q_0)$. The objective is then to maximize the resulting
lower bound subject to $\rho_z^*$ being sufficiently close to the entropic coupling density $\rho_z=\rho_\varepsilon^{P_z,Q_0}$ uniformly in $z$, so that the lower bound transfers.

\subsubsection*{Step 1: Lower bound for $\rho_z^*$}
We apply Assouad's lemma to the perturbation family $P_z$ constructed in
Section~\ref{sec:warmup}, restricted to $z\in\{-1,1\}^m$
and $0<t\leq1/4$. 
By~\eqref{eq:explicit-coupling}, the unregularized density $\rho_z^*$ satisfies
\[
 \rho_z^*(v_i^+,v_i^-+v)
 =
 \begin{cases}
 \dfrac{2mt}{1+t}, & z_i=1,\\[6pt]
 0, & z_i=-1.
 \end{cases}
\]
Given an estimator $\widehat\rho$, set $\widehat z_i=1$ if
$\widehat\rho(v_i^+,v_i^-+v)\geq mt/(2(1+t))$ and $\widehat z_i=-1$ otherwise.
Since $P_z(v_i^+)Q_0(v_i^-+v)=(1+tz_i)/(4m^2)\geq3/(16m^2)$, we obtain
\[
 H^2_{P_z\otimes Q_0}(\widehat\rho,\rho_z^*)
 \gtrsim\frac{t}{m}\sum_{i=1}^m
 \mathbf{1}_{\{\widehat z_i\neq z_i\}}.
\]
Writing $z^{(i)}$ for the vector obtained by reversing the $i$th sign of $z$,
we have $\chi^2(P_z,P_{z^{(i)}})=4t^2/(m(1-t^2))$. Consequently, if
$nt^2/m\leq1/16$, then
\[
 \TV(P_z^{\otimes n},P_{z^{(i)}}^{\otimes n})
 \leq\frac12\sqrt{
 (1+\chi^2(P_z,P_{z^{(i)}}))^n-1}
 \leq\frac12,
\]
and Assouad's lemma yields
\[
 2^{-m}\sum_z\E_z
 H^2_{P_z\otimes Q_0}(\widehat\rho,\rho_z^*)
 \gtrsim t.
\]
Applying 
$H^2(\widehat\rho,\rho_z)\geq\frac12 H^2(\widehat\rho,\rho_z^*)-H^2(\rho_z^*,\rho_z)$,
we obtain, for some absolute constant $c>0$,
\begin{equation}\label{eq:coupling-transfer}
 R_n^\rho(\varepsilon)
 \geq ct-\sup_z
 H^2_{P_z\otimes Q_0}(\rho_z^*,\rho_z).
\end{equation}
\subsubsection*{Step 2: Approximating the entropic optimal coupling by $\pi_z^*$}

To keep the lower bound in~\eqref{eq:coupling-transfer}
of order $t$, we seek to bound the approximation error
by $ct/2$. As in Section~\ref{sec:entropic}, we identify
the support of $Q_0$ with that of $P_0$ by translation
and work with the effective cost $\widetilde c$.
Let $\pi_z=\pi_\varepsilon^{P_z,Q_0}$ be the optimal
entropic coupling. Since
\[
 H^2_{P_z\otimes Q_0}(\rho_z^*,\rho_z)
 \leq \KL(\pi_z^*\|\pi_z),
\]
it suffices to bound the KL divergence between the
two couplings.

To do so without computing $\pi_z$, we seek a positive
matrix $G$ that agrees with $\pi_z^*$ on its support
and has the same Gibbs form as $\pi_z$, without
imposing the marginal constraints. In particular,
$\log(G/\pi_z)$ is additive in $x$ and $y$.
Since $\pi_z^*$ and $\pi_z$ have identical marginals,
\begin{equation}\label{eq:excess-mass}
\begin{aligned}
 \KL(\pi_z^*\|\pi_z)
 &=\sum_{x,y}\pi_z^*(x,y)
   \log\frac{G(x,y)}{\pi_z(x,y)}\\
 &=\sum_{x,y}\pi_z(x,y)
   \log\frac{G(x,y)}{\pi_z(x,y)}\\
 &\leq\sum_{x,y}\big(G(x,y)-\pi_z(x,y)\big)\\
 &=\sum_{(x,y)\notin\operatorname{supp}(\pi_z^*)}G(x,y),
\end{aligned}
\end{equation}
where the inequality follows from $\log u\leq u-1$.
Thus, it suffices to construct such a matrix $G$
assigning little mass outside the support of $\pi_z^*$.

Since $\widetilde c(x,x)=0$, we can match the diagonal
entries by taking
\[
 G(x,y)=\pi_z^*(x,x)
 \exp\left(
 \frac{w(y)-w(x)-\widetilde c(x,y)}{\varepsilon}
 \right)
\]
for some function $w$ to be chosen.
Let $x_i=v_i^{z_i}$ and $y_i=v_i^{-z_i}$.
By~\eqref{eq:explicit-coupling}, the only remaining
nonzero entries of $\pi_z^*$ are
$\pi_z^*(x_i,y_i)=t\pi_z^*(x_i,x_i)$, so matching
these entries requires
\[
 w(y_i)-w(x_i)
 =\widetilde c(x_i,y_i)+\varepsilon\log t.
\]
Taking $w(x_i)=0$ for every $i$ determines $w$,
and hence $G$, which now agrees with $\pi_z^*$
on its support.

Assume that $e^{-a_ph^s/\varepsilon}\leq t$.
Since $a_ph^s\leq\widetilde c(x_i,y_i)\leq b_ph^s$,
we have $0\leq w\leq b_ph^s$. In particular,
\[
 G(y_i,x_i)
 \leq\pi_z^*(y_i,y_i)e^{-a_ph^s/\varepsilon}.
\]
For points $x$ and $y$ belonging to distinct pairs,
we have
\[
 G(x,y)\leq\pi_z^*(x,x)
 \exp\left(
 \frac{b_ph^s-a_p\norm{x-y}^s}{\varepsilon}
 \right).
\]
To control these contributions, we choose the support
points on the lattice $h\mathbb Z^d$ and require
distinct pairs to be separated by at least $Mh$,
where $M$ is a fixed constant satisfying
$a_pM^s\geq2(a_p+b_p)$.
Such a configuration exists whenever $mh^d\leq c_1$
for a sufficiently small constant $c_1=c_1(d,p)>0$.
It follows that
\[
 G(x,y)\leq\pi_z^*(x,x)e^{-a_ph^s/\varepsilon}
 e^{-a_p\norm{x-y}^s/(2\varepsilon)}
\]
for points in distinct pairs. Moreover, since
$a_ph^s/\varepsilon\geq\log(1/t)\geq1$,
\[
 \sum_y e^{-a_p\norm{x-y}^s/(2\varepsilon)}
 \leq\sum_{k\in\mathbb Z^d}e^{-\norm{k}^s/2}
 \lesssim 1.
\]
Summing the off-support entries in
\eqref{eq:excess-mass} and using
$\sum_x\pi_z^*(x,x)\leq1$ gives
\[
 \sup_z H^2_{P_z\otimes Q_0}(\rho_z^*,\rho_z)
 \lesssim_{d,p}e^{-a_ph^s/\varepsilon}.
\]

\subsubsection*{Step 3: The resulting optimization problem}
Substituting the bound above into~\eqref{eq:coupling-transfer}, it suffices
to solve
\begin{equation}\label{eq:coupling-opt}
 \operatorname*{maximize}_{m,h,t}\;t
 \quad\text{subject to}\quad
 \begin{cases}
 mh^d\leq c_1,\\
 0<t\leq1/4,\\
 nt^2/m\leq1/16,\\
 e^{-a_ph^s/\varepsilon}\leq c_2t,
 \end{cases}
\end{equation}
for sufficiently small constants $c_1, c_2>0$. For $m\leq n$, the packing and information constraints
suggest taking
\[
    h=bm^{-1/d},\qquad
    t=\frac{1}{4}\sqrt{\frac{m}{n}},
\]
where $b>0$ is sufficiently small. Since $t$ is
increasing in $m$, we seek the largest $m$ compatible
with the remaining constraint.
Writing $u=h^s/\varepsilon$, we have
\[
    \frac{e^{-a_ph^s/\varepsilon}}{t}
    =4b^{-d/2}\sqrt{n\varepsilon^{d/s}}\,
    u^{d/(2s)}e^{-a_pu}
    \lesssim\sqrt{n\varepsilon^{d/s}}e^{-a_pu/2}.
\]
Consequently, the remaining constraint is satisfied
whenever $h^s\geq C\varepsilon\log(e+n\varepsilon^{d/s})$
for a sufficiently large constant $C=C_{d,p}$.
We may therefore take
\[
    m=\left\lfloor n\wedge
    \left(\frac{b^s}{C\varepsilon\log(e+n\varepsilon^{d/s})}
    \right)^{d/s}\right\rfloor,
\]
which is at least 1 provided
$\varepsilon\leq c_{d,p}/\log n$ for sufficiently small
$c_{d,p}>0$. This yields
\[
    R_n^\rho(\varepsilon)\gtrsim t
    \asymp 1\wedge n^{-1/2}
    \big(\varepsilon\log(e+n\varepsilon^{d/s})\big)^{-d/(2s)},
\]
completing the proof of the lower bound in
Theorem~\ref{thm:coupling}.

\section{Upper bounds}\label{sec:upper}
\subsection{The entropic cost}
We now establish the upper bound in Theorem~\ref{thm:cost}. 
By the triangle inequality and independence of the two samples,
it suffices to establish the upper bound for
$\E|T_\varepsilon(P_n,Q)-T_\varepsilon(P,Q)|$ uniformly over $P$ and $Q$. 

Let $(f,g)$ and $(\widehat f,\widehat g)$ be optimal potentials
for $(P,Q)$ and $(P_n,Q)$, respectively, normalized so that
$g(0)=\widehat g(0)=0$. Let
$\rho=e^{(f\oplus g-c)/\varepsilon}$ denote the density of the
optimal coupling for $(P,Q)$. Applying
\eqref{eq:bregman} to $V(P)=T_\varepsilon(P,Q)$ gives
\[
 T_\varepsilon(P_n,Q)-T_\varepsilon(P,Q)=(P_n-P)f+D(P_n),
\]
Since $f = -\varepsilon \log \int e^{(g - c)/\varepsilon} dQ$, and $0 \leq c(x,y) \leq d^{p/2}$, we have $\operatorname{osc}(f) \leq d^{p/2}$, and
$\mathbb E|(P_n-P)f|
\lesssim n^{-1/2}$. It remains to bound $\E D(P_n)$.

To this end, observe that the measure
$\rho\dd(P_n\otimes Q)$ has first marginal $P_n$
and second marginal $\beta\dd Q$, where $\beta(y):=\int\rho(x,y)\dd P_n(x).$
Since $\Phi_{P_n,Q}(f,g)=P_nf+Qg$, applying
\cite[Proposition~13]{stromme} gives
\begin{equation}\label{eq:concave}
 D(P_n)
 =\Phi_{P_n,Q}(\widehat f,\widehat g)
   -\Phi_{P_n,Q}(f,g) \leq Q[(1-\beta)(\widehat g-g)].
\end{equation}
Let $\F$ denote the class of optimal potentials $g$
normalized by $g(0)=0$, as $P$, $Q$ and $\varepsilon$ vary.
For $\varphi\in\F$, write  $Z_\varphi:=Q[(1-\beta)\varphi]$ and $K\varphi(x):=\int\varphi(y)\rho(x,y)\dd Q(y)$.
By \eqref{eq:concave},
\[
 D(P_n)\leq Z_{\widehat g}-Z_g
 \leq\sup_{\varphi,\psi\in\F}|Z_\varphi-Z_\psi|.
\] \eqref{eq:marg} gives $1-\beta(y) = (P - P_n) \rho(\cdot,y)$, which implies that $Z_\varphi=(P-P_n)K\varphi$ and $\norm{K\varphi-K\psi}_\infty \leq\norm{\varphi-\psi}_\infty$. A straightforward computation shows that $\E Z_\varphi = 0$. Furthermore, if we set $h := K\varphi - K\psi$, then $\sqrt{n} (Z_\varphi - Z_\psi) = \frac{1}{\sqrt{n}} \sum_{i=1}^n(Ph - h(X_i))$. It follows from Hoeffding's lemma that:
\[
\begin{aligned}
\mathbb E\exp\left(\lambda\sqrt n(Z_\varphi-Z_\psi)\right) &=\prod_{i=1}^n
\mathbb E\exp\left(
\frac{\lambda}{\sqrt n}(Ph-h(X_i))
\right)\\
&\leq\prod_{i=1}^n
\exp\left(
\frac{\lambda^2}{8n}\operatorname{osc}(h)^2
\right)\\
&\leq\exp\left(
\frac{\lambda^2}{2}\|\varphi-\psi\|_\infty^2
\right)
\end{aligned}
\]
for any $\lambda \in \R$. Thus, $\sqrt n Z_\varphi$ is a centered sub-Gaussian process with respect to the supremum norm. Applying Dudley's
entropy integral \cite[Theorem~5.22]{wainwright}
gives, for $0<\tau\leq1$,
\begin{equation}\label{eq:dudley}
 \E D(P_n)
 \lesssim
 \E\sup_{\substack{\varphi,\psi\in\F\\
              \norm{\varphi-\psi}_\infty\leq\tau}}
 |Z_\varphi-Z_\psi|
 +\frac1{\sqrt n}
 \int_{\tau/4}^{2d^{p/2}}
 \sqrt{\log N(u,\F,\norm{\cdot}_\infty)}\dd u.
\end{equation}
To bound the first term, observe that
\[
 \E\sup_{\substack{\varphi,\psi\in\F\\
              \norm{\varphi-\psi}_\infty\leq\tau}}
 |Z_\varphi-Z_\psi|
 \leq\tau\E Q|1-\beta|
 \leq\tau\left(2\wedge
       \sqrt{\E Q(1-\beta)^2}\right),
\]
where we used $Q\beta=1$ and the Cauchy--Schwarz
inequality. Since $\beta(y)$ is the empirical average
of $n$ independent random variables $\rho(X_i,y)$
with mean one, a direct calculation shows
\[
 \E Q(1-\beta)^2=\frac{\kappa-1}{n},
 \qquad
 \kappa:=\int\rho^2\dd(P\otimes Q).
\]
By the second moment estimate Lemma~\ref{lem:kappa}, we have that:
\[
    \E\sup_{\substack{\varphi,\psi\in\F\\
              \norm{\varphi-\psi}_\infty\leq\tau}}
 |Z_\varphi-Z_\psi| \leq \tau \left(2 \wedge \sqrt{\frac{\kappa}{n}} \right) \lesssim \tau(1\wedge n^{-1/2}\varepsilon^{-d/(2s)}).
\]

We now bound the second term in \eqref{eq:dudley}.
By the Gibbs variational formula, every $g\in\F$
admits the representation
\[
 g(y)=\inf_{\nu\in\mathcal P([0,1]^d)}
 \left\{\int c(x,y)\dd\nu(x)-\nu f
       +\varepsilon\KL(\nu\|P)\right\}.
\]
Thus, $g$ is $\bar c$-concave for the cost
$\bar c(y,\nu):=\int c(x,y)\dd\nu(x)$.
Since $\bar c(\cdot,\nu)$ is uniformly $s$-H\"older
smooth and $\norm g_\infty\leq d^{p/2}$,
\cite[Lemma~A.4]{hsm} gives, after rescaling,
\[
 \log N(u,\F,\norm{\cdot}_\infty)\lesssim u^{-d/s},
 \qquad 0<u\leq2d^{p/2}.
\]
Substituting both estimates into \eqref{eq:dudley}
and using $d>2s$, we obtain
\[
 \E D(P_n)
 \lesssim
 \tau\left(1\wedge n^{-1/2}\varepsilon^{-d/(2s)}\right)
 +n^{-1/2}\tau^{1-d/(2s)}.
\]
Balancing the two terms gives
$\tau=\varepsilon\vee n^{-s/d}$, yielding
\[
 \E D(P_n)
 \lesssim n^{-1/2}\tau^{1-d/(2s)}
 =n^{-s/d}\wedge n^{-1/2}\varepsilon^{1-d/(2s)},
\]
which proves the claim.

\subsection{The optimal coupling density}
\label{sec:coupling-upper}

We show that the expected squared Hellinger error of
$\widehat\rho_n$ is controlled by the bias of the
empirical EOT cost.
Set $N:=n+1$ and let $X_N\sim P$ and $Y_N\sim Q$
be independent of each other and of the original samples.
Write $\mu_N=P_N\otimes Q_N$,
$\rho_N=\rho_\varepsilon^{P_N,Q_N}$ and
$\rho=\rho_\varepsilon^{P,Q}$. By construction of
$\widehat\rho_n$ and exchangeability of samples,
\[ \E H^2_{P\otimes Q}(\widehat\rho_n,\rho)
 =\E\left(\sqrt{\rho_N(X_N,Y_N)}
          -\sqrt{\rho(X_N,Y_N)}\right)^2
 =\E H^2_{\mu_N}(\rho_N,\rho).
\]
Let $(f,g)$ and $(f_N,g_N)$ be optimal potentials
for $(P,Q)$ and $(P_N,Q_N)$, respectively.
Since $\varepsilon\log(\rho_N/\rho)=(f_N-f)\oplus(g_N-g)$,
applying~\eqref{eq:marg} to $\rho_N$ and using
\eqref{eq:dual} gives
\[ T_\varepsilon(P_N,Q_N)-\Phi_{P_N,Q_N}(f,g)=\varepsilon\int\left(
 \rho_N\log\frac{\rho_N}{\rho}-\rho_N+\rho
 \right)\dd\mu_N\geq\varepsilon H^2_{\mu_N}(\rho_N,\rho),
\]
where we used $a\log(a/b)-a+b\geq(\sqrt a-\sqrt b)^2$. Since $\E\Phi_{P_N,Q_N}(f,g)=T_\varepsilon(P,Q)$, taking expectations and applying Theorem~\ref{thm:cost},
we obtain
\[
 \E H^2_{P\otimes Q}(\widehat\rho_n,\rho)
 \leq\frac{\E T_\varepsilon(P_N,Q_N)-T_\varepsilon(P,Q)}{\varepsilon}
 \lesssim n^{-1/2}\varepsilon^{-d/(2s)}.
\]
Moreover, since $\int\rho_N\dd\mu_N=1$ and
$\E\int\rho\dd\mu_N=1$, we have
\[
 \E H^2_{\mu_N}(\rho_N,\rho)
 \leq\E\int(\rho_N+\rho)\dd\mu_N=2.
\]
This completes the proof of the upper bound in
Theorem~\ref{thm:coupling}.

\section{Conclusion}
We have established joint minimax rates, up to
logarithmic factors, for estimating the EOT cost
and the density of its optimal coupling in the
small-$\varepsilon$ regime. In particular, our results quantify the extent to which entropic
regularization can alleviate the curse of dimensionality. When $\varepsilon$ decreases faster than $n^{-s/d}$, regularization no longer
improves the minimax rate for estimating the transport cost, while for coupling
density even uniformly consistent estimation becomes impossible. It remains open how the minimax risk
for estimating the coupling density behaves beyond
the regularization regime covered by our lower bound.

Beyond entropic optimal transport, our lower-bound
method provides a systematic way to construct
minimax lower bounds from
the geometry of the approximate subdifferential.
It would be interesting to determine for which
other functionals this approach yields
sharp minimax lower bounds. In particular, we expect this approach to extend to other
regularized transport problems, such as quadratically
regularized optimal transport \cite{gns}. The approach may also extend to nonconvex optimization
problems. Indeed, the testing argument underlying
Proposition~\ref{prop:fuzzy} does not require convexity
once~\eqref{eq:l1-comparison} is established.
For instance, in the case of Gromov--Wasserstein
distances, one could exploit local duality as in
\cite{low} to identify an auxiliary problem and,
as in Section~\ref{sec:coupling-lower}, transfer a
lower bound for the auxiliary problem to the original
one.

\section*{Acknowledgment of AI use}
The authors conceived the idea of using subdifferential geometry in the context of a different but related problem, and recognized that this approach could be applied to entropic optimal transport. The constrained optimization formulation presented in this paper then emerged from successive interactions with GPT-6.2 Astra.
The authors also used GPT-6.3 Astra to assist with the drafting and revision of the manuscript. The authors take full responsibility for the contents of this paper.

\printbibliography
\newpage

\appendix
\section{Auxiliary lemmas for Proposition~\ref{prop:fuzzy}}\label{app:prop}

\begin{lemma}\label{lem:abs}
Let $K\geq1$ be an integer and $0<a\leq1/(4K)$. There are probability measures $\Lambda_0$ and $\Lambda_1$ on $[-1,1]$ with $\int x^r\dd\Lambda_0=\int x^r\dd\Lambda_1$ for $r=0,\dots,K$ and
\[
 \int|x|\dd\Lambda_1\geq\frac a{1+3Ka},\qquad\int|x|\dd\Lambda_0\leq6Ka^2.
\]
\end{lemma}

\begin{proof}
Let $\rho_a=\frac12(\delta_a+\delta_{-a})$. The measures
$\rho_a$ and $\delta_0$ have first absolute moments $a$
and $0$, respectively, but their even moments differ.
Our strategy is to modify these two measures so that
their first $K$ moments agree while keeping the changes
in their first absolute moments small.

\medskip
\noindent\emph{Step 1. Bounding the moment discrepancy.}
Let $\mathcal Q_K$ denote the space of polynomials of
degree at most $K$, and define the moment discrepancy
$
L(q):=\int q \dd(\rho_a-\delta_0)
=\frac12\big(q(a)+q(-a)\big)-q(0).
$
Writing $w_a(x)=|x|+a$, we first establish the bound
\begin{equation}\label{eq:weighted_poly_bound}
|L(q)|\leq 6Ka^2\left\|\frac{q}{w_a}\right\|_\infty,
\qquad q\in\mathcal Q_K.
\end{equation}
It suffices to consider $q$ satisfying
$|q(x)|\leq|x|+a$ for all $x\in[-1,1]$. Since replacing
$q$ by its even part preserves this bound and leaves
$L(q)$ unchanged, we may assume that $q$ is even.
Consequently, we can write $q(x)-q(0)=x\widetilde q(x),$
where $\widetilde q$ is a polynomial of degree at most
$K-1$ satisfying $\widetilde q(0)=0$.

We claim that $\|\widetilde q\|_\infty\leq 3$.
Indeed, since $|q(0)|\leq a$, for $a\leq|x|\leq1$ we have
$
|\widetilde q(x)|
\leq 3.
$
To control $\widetilde q$ on $[-a,a]$, let
$M=\|\widetilde q\|_\infty$. By Bernstein's inequality,
\[
|\widetilde q'(x)|
\leq\frac{(K-1)M}{\sqrt{1-x^2}}
\leq 2KM,
\qquad |x|\leq a\leq\frac14.
\]
Since $\widetilde q(0)=0$ and $a\leq 1/(4K)$, integrating
this bound gives $|\widetilde q(x)|\leq 2KMa\leq M/2$
for $|x|\leq a$.
Combining the two bounds yields $M\leq\max\{3,M/2\}$,
and hence $M\leq 3$. In particular,
$
|L(q)|=a|\widetilde q(a)|
\leq 2KMa^2\leq 6Ka^2,
$
which proves~\eqref{eq:weighted_poly_bound}.

\medskip
\noindent\emph{Step 2. Constructing a signed measure.}
We now use~\eqref{eq:weighted_poly_bound} to represent
$L(q)$ by a signed measure of small
weighted total variation. Define the linear functional
$
T(q/w_a):=L(q)
$
on the subspace $\{q/w_a:q\in\mathcal Q_K\}$ of
$C[-1,1]$. By~\eqref{eq:weighted_poly_bound}, its operator
norm is at most $6Ka^2$. By Hahn--Banach, there then exists an extension of $T$ to $C[-1,1]$ with the same operator norm. By the Riesz representation theorem, for each $\mathcal Q_K$ there exists a finite
signed measure $\nu$ on $[-1,1]$ such that
$L(q)=\int\frac{q}{w_a}\dd\nu$ with 
$|\nu|([-1,1])\leq 6Ka^2$. Defining $\dd\sigma=w_a^{-1}\dd\nu$, we obtain
\begin{equation}\label{eq:signed_correction}
\int q\dd\sigma=L(q)
\quad\text{for all }q\in\mathcal Q_K,
\qquad
\int (|x|+a)\dd|\sigma|(x)\leq 6Ka^2.
\end{equation}

\medskip
\noindent\emph{Step 3. Constructing the moment-matching
probability measures.}
Let $\sigma=\sigma_+-\sigma_-$ be the Jordan decomposition
of $\sigma$. Since $L(1)=0$, the measures $\sigma_+$ and
$\sigma_-$ have the same mass, say $\theta$.
By~\eqref{eq:signed_correction},
\[
2a\theta=a|\sigma|([-1,1])
\leq\int(|x|+a)\dd|\sigma|(x)
\leq 6Ka^2,
\]
so that $\theta\leq 3Ka$. We can now correct the moments of $\rho_a$ and $\delta_0$
by defining
\[
\Lambda_1=\frac{\rho_a+\sigma_-}{1+\theta},
\qquad
\Lambda_0=\frac{\delta_0+\sigma_+}{1+\theta}.
\]
Both are probability measures on $[-1,1]$. Moreover,
for every $q\in\mathcal Q_K$, $(1+\theta)\int q\dd(\Lambda_1-\Lambda_0) = L(q)-\int q\dd\sigma$, which vanishes. Thus, $\Lambda_0$ and $\Lambda_1$ match their first $K$
moments. Finally, their first absolute moments satisfy
\begin{align*}
\int|x|\dd\Lambda_1(x)
&\geq\frac{a}{1+\theta}
\geq\frac{a}{1+3Ka},\\
\int|x|\dd\Lambda_0(x)
&\leq\int(|x|+a)\dd|\sigma|(x)
\leq 6Ka^2,
\end{align*}
as desired.
\end{proof}

\begin{lemma}\label{lem:tv}
In the setting of Section~\ref{sec:prop}, let $\Lambda_0$ and $\Lambda_1$ be probability measures on $[-1,1]$ whose moments of orders $1,\dots,K$ agree, and let $\mathbb M_b=\int P_z^{\otimes n}\dd\Lambda_b^{\otimes m}(z)$ for $b=0,1$. If $n\chi^2\leq e^{-3}K$, the total variation distance between $\mathbb M_0$ and $\mathbb M_1$ is at most $me^{-K}$.
\end{lemma}

\begin{proof}
We interpolate one coordinate at a time: for $0\leq i\leq m$, let $\mathbb H_i$ be the mixture of $P_z^{\otimes n}$ when $z_j$ has law $\Lambda_1$ for $j\leq i$ and $\Lambda_0$ for $j>i$, independently, so that $\mathbb H_0=\mathbb M_0$ and $\mathbb H_m=\mathbb M_1$. The mixtures $\mathbb H_{i-1}$ and $\mathbb H_i$ differ only in the law of $z_i$. Fix the other coordinates, and let $\bar P$ be $P_z$ with $z_i=0$, so that $P_z=\bar P+z_ik_i$, and $\chi_i^2=\int(\dd k_i/\dd\bar P)^2\dd\bar P\leq\chi^2$. For $|x|\leq1$ the likelihood ratio of $(\bar P+xk_i)^{\otimes n}$ to $\bar P^{\otimes n}$ is $L_x=\prod_{j=1}^n(1+x(\dd k_i/\dd\bar P)(X_j))$, and since $k_i$ has total mass zero,
\[
 \E_{\bar P^{\otimes n}}L_xL_y=(1+xy\chi_i^2)^n=\sum_{r=0}^n\binom nr\chi_i^{2r}x^ry^r.
\]
With $\Delta_r=\int x^r\dd(\Lambda_1-\Lambda_0)$, which vanishes for $r\leq K$ and satisfies $|\Delta_r|\leq2$, the Cauchy--Schwarz inequality bounds the total variation distance between the mixtures of $(\bar P+xk_i)^{\otimes n}$ over $\Lambda_1$ and $\Lambda_0$ by
\[
 \frac12\Big(\E_{\bar P^{\otimes n}}\Big(\int L_x\dd(\Lambda_1-\Lambda_0)(x)\Big)^2\Big)^{1/2}=\frac12\Big(\sum_{r>K}\binom nr\chi_i^{2r}\Delta_r^2\Big)^{1/2}\leq\Big(\sum_{r>K}\frac{(n\chi^2)^r}{r!}\Big)^{1/2}.
\]
As $n\chi^2\leq e^{-3}K$ and $r!\geq(r/e)^r$, the term of order $K+1$ of the last series is at most $e^{-2(K+1)}$ and the ratio of consecutive terms is at most $e^{-3}$, so the series is at most $e^{-2(K+1)}/(1-e^{-3})\leq e^{-2K}$. Averaging over the other coordinates and summing over $i$ proves the claim.
\end{proof}

\section{Second moment estimate for optimal coupling density}\label{app:upper}
The following estimate bounds the second moment of the optimal coupling density uniformly over
the marginals, sharpening the estimate $\kappa\lesssim\varepsilon^{-d}$ of
\cite[Lemma~16]{stromme} for Lipschitz costs to
$\kappa\lesssim\varepsilon^{-d/s}$ for the powered cost with $p>1$. 
\begin{lemma}\label{lem:kappa}
For all distributions $P$ and $Q$ on $[0,1]^d$ and
$0<\varepsilon\leq1$,
\[
 \int\rho^2\dd(P\otimes Q)\lesssim\varepsilon^{-d/s}.
\]
\end{lemma}

\begin{proof}
By cyclical invariance
\cite[Definition~2.1 and Proposition~2.2]{bgn}, for any two pairs $(x,y)$ and $(x',y')$, we have
\[
 \frac{\rho(x,y)\rho(x',y')}
      {\rho(x,y')\rho(x',y)}
 =e^{\Delta/\varepsilon},
 \qquad
 \Delta:=c(x,y')+c(x',y)-c(x,y)-c(x',y').
\]
Suppose $E$ is a measurable set of pairs such that
$\Delta\leq\varepsilon$ whenever both pairs belong to $E$.
Writing $\pi_\varepsilon$ for the optimal coupling, integrating
over $(x',y')\in E$ against $P\otimes Q$ gives, for
$(x,y)\in E$,
\[
 \rho(x,y)\pi_\varepsilon(E)
 \leq e\int\rho(x,y')\dd Q(y')
        \int\rho(x',y)\dd P(x')
 =e,
\]
by \eqref{eq:marg}. Consequently,
\[
 \int_E\rho^2\dd(P\otimes Q)
 =\int_E\rho\dd\pi_\varepsilon\leq e.
\]
It therefore suffices to partition $[0,1]^d\times[0,1]^d$
into $O(\varepsilon^{-d/s})$ such sets.

For $p\leq1$, we have
$\Delta\leq2\norm{x-x'}^p$ by subadditivity.
For $p>1$, the key observation is that $\Delta$ can be
bounded in terms of the distance between the midpoints
of the two pairs. Indeed, writing $H(w)=\norm w^p$ and
setting
\[
 w=\frac{(x-y)+(x'-y')}{2},
 \qquad
 u=\frac{(x+y)-(x'+y')}{2},
\]
convexity of $H$ gives
\[
 \Delta
 \leq H(w+u)+H(w-u)-2H(w)
 \lesssim\norm u^s,
\]
where the last inequality follows from the
$(s-1)$-H\"older continuity of $\nabla H$ on bounded sets.

Partition $[0,1]^d$ into $O(\varepsilon^{-d/s})$ cubes of
diameter at most $a_{d,p}\varepsilon^{1/s}$, with $a_{d,p}>0$
sufficiently small. Taking the preimages of these
cubes under $(x,y)\mapsto x$ for $p\leq1$ and
$(x,y)\mapsto(x+y)/2$ for $p>1$ gives the desired
partition.
\end{proof}

\section{Proof of Corollary~\ref{cor:subgauss}}

Following the truncation argument of \cite{hw}, let
$R=2\sqrt{\log n}$ and denote by $P^R$ and $Q^R$ the images
of $P$ and $Q$ under the projection $\Pi_R$ onto the
closed ball of radius $R$ centered at the origin.
By the data processing inequality, projecting a coupling
or lifting it using the conditional distributions given
the projections cannot increase the KL divergence.
Consequently,
\[
 \begin{aligned}
 |T_\varepsilon(P,Q)-T_\varepsilon(P^R,Q^R)|
 &\leq\sup_{\pi\in\Pi(P,Q)}
 \int\big|\norm{x-y}^p-\norm{\Pi_Rx-\Pi_Ry}^p\big|
 \dd\pi(x,y)\\
 &\lesssim\int_{\norm x>R}\norm x^p\dd P(x)
 +\int_{\norm y>R}\norm y^p\dd Q(y)\\
 &\lesssim e^{-R^2/2}=n^{-2},
 \end{aligned}
\]
where the last inequality follows from the sub-Gaussian
assumption. The same bound holds in expectation for the
empirical measures.
Since $P^R$ and $Q^R$ are supported on $[-R,R]^d$,
rescaling to $[0,1]^d$ and applying
Theorem~\ref{thm:cost} gives
\[
 \begin{aligned}
 \E|T_\varepsilon(P_n,Q_n)-T_\varepsilon(P,Q)|
 &\lesssim n^{-2}
 +(2R)^p \left[
    n^{-s/d}\wedge n^{-1/2}
    \left(\frac{\varepsilon}{(2R)^p}\right)^{1-d/(2s)}
\right] \\
 &\lesssim (\log n)^{p/2}n^{-s/d}
 \wedge (\log n)^{pd/(4s)}n^{-1/2}\varepsilon^{1-d/(2s)}.
 \end{aligned}
\]

For the lower bound, observe that every distribution
supported on $[0,a]^d$, with $a=\sqrt{\log(2)/d}$,
satisfies the sub-Gaussian assumption. The result
therefore follows by rescaling the lower bound of
Theorem~\ref{thm:cost} for $\varepsilon\leq a^p$ and applying
the parametric lower bound for $\varepsilon>a^p$.
\end{document}